\documentclass{article}
\usepackage{amsmath}
\usepackage{amsfonts}
\usepackage{amsthm}
\usepackage{amssymb}
\usepackage{centernot}
\usepackage{url}

\newtheorem{Theorem}{Theorem}

\def\Legendre#1#2{\left( \frac{#1}{#2} \right)}

\begin{document}

Finding all solutions to $a^x+b^y = c^z$ for small values of $a$ and $b$   

\bigskip 

Montana Brobston, Kyle Brown, Jake Foster, Yazmily Sanyet Virola, Robert Styer

MSC:  11D61. Keywords: exponential Diophantine equations, ChatGPT. 

\today

\begin{abstract}  
We find all solutions $(x,y,z,c)$ in positive integers to $a^x + b^y = c^z$ for each coprime pair $\{ a,b\}$ with $2 \le a, b \le 20$.  
\end{abstract} 

\section{Introduction}  

Many people have studied the number of solutions $(x,y,z)$ in positive integers to the equation 
$$ a^x + b^y = c^z,  \gcd(a,b)=1, \eqno{(1)}$$
where $a$, $b$, $c$ are positive integers greater than one.  

A long series of papers, with the final details worked out in Miyazaki and Pink \cite{MP}, show that, for given integers $a>1$, $b>1$, $c>1$ with $\gcd(a,b)=1$, (1) has at most two solutions, except for $3^x + 5^y = 2^z$ which has the three solutions $3^1 + 5^1 = 2^3$, $3^3 + 5^1 = 2^5$, and $3^1 + 5^3 = 2^7$.  (See \cite{MP} for background history.)  Several recent papers (such as \cite{MP3}) have given partial results towards the conjecture that equation (1) has at most one solution (except for a list of known exceptions).       

When $z=1$, for given $a$ and $b$, $a^x + b^y = c$ has infinitely many values of $c$ with a solution; for given $a$, $b$, $c$, it is easy to determine if $a^x + b^y = c$ has a solution or not. So for the remainder of this paper, we will always assume $z>1$ (though we allow $x=1$ or $y=1$).

Computer searches suggest that for most $a$, $b$, $c$, equation (1) has no solutions.  This paper examines small values of $a$ and $b$ and verifies that for almost all values $c$, equation (1) has no solutions.  

\begin{Theorem} 
Consider the Diophantine equation $a^x + b^y = c^z$ with $2 \le a < b \le 20$, $\gcd(a,b)=1$. $a$ and $b$ not perfect powers, $z \ge 2$, and $c \ge 2$. There are precisely 53 solutions $(x,y,z,c)$ in positive integers to (1), given in the table in Section 5; the solutions all have $x \le 9$, $y \le 4$, $c \le 499$.  
\end{Theorem}

The proof uses a mix of elementary and computational methods plus references to papers that use high powered methods; we used artificial intelligence (ChatGPT) to solve the last few cases (see Section 4).

\section{Case $z \ge 3$}  

A recent paper \cite{CG} by Cazorla Garc\'\i a provides most of the results needed to prove our theorem when $z \ge 3$.  

\begin{Theorem}[Cazorla Garc\'\i a]
Let $C_1$, $q$ be integers with $1 \le C_1 \le 20$ and $2 \le q < 25$, with $C_1$ squarefree and $q$ prime. Then, all integer solutions $(x, y, \alpha, n)$ to the equation:
$$
C_1 x^2 + q^\alpha = y^n, \gcd(C_1 x, q, y) = 1, x, y > 0, \alpha > 0, n \ge 3, \eqno{(2)}$$
are given in Table 1 of the paper \cite{CG}.
\end{Theorem}

We note that the solutions in his tables satisfy $x \le 843570$, $y \le 16223$, $\alpha \le 33$, $n \le 11$, except for the impressively large solution $(C_1, q, x, y, \alpha,n) = (19, 13, 468200376, 1608937, 6, 3)$.  Since $2^{20} > 843570 \ge x$ we can easily check for all solutions to (1) for $ 2 \le a, b \le 20$ with $x, y \le 20$ and thus find all of the solutions in \cite{CG} which are of the form (1).  

There are 71 pairs $\{a,b\}$ with $\gcd(a,b)=1$, $2 \le a,b \le 20$, and $a$ and $b$ are not perfect powers. Of these, only the pair $\{14,15\}$ is not covered by Theorem 2, since every other pair has either $a$ or $b$ prime. Without loss of generality we can assume $b$ is prime.  If (1) has a solution with $b$ prime, then in (2) set $y = c$, $n = z$, $q=b$, $\alpha = y$; when $x$ is even, set $C_1=1$ and $x = a^{x/2}$; when $x$ is odd, letting $a = C_1 a_1^2$ where $C_1$ is the squarefree part of $a$, we set $x = a_1 a^{(x-1)/2} $. Thus, Theorem 2 gives the complete list of all solutions to (1) for $2 \le a, b \le 20$ and $z \ge 3$ except for one pair, namely, $\{14, 15\}$.     

For the case $\{ 14, 15 \}$, we can use a theorem of Scott \cite[Theorem 2]{St}.

\begin{Theorem}[Scott]  
Let $R$ be a set of positive rational primes, let $S$ be the set of all integers greater than one all of whose prime divisors are in $R$, and let $T$ be the set of all integers in $S$ divisible by every prime in $R$.  Let $P$ and $Q$ be relatively prime squarefree integers such that $PQ \in T$.  Take $A, B \in S$ such that $AB \in T$, $\gcd(A,B)=1$, and $(AB/P)^{1/2}$ is an integer.  

Then for odd $c$ with $\gcd(c, AB)=1$, suppose 
$$ A + B = c^z  \eqno{(2.4)}$$ 
has a solution $z$.  Then 
$$ z \big\vert \frac{3^{u+v}}{2} h(-P) t_k \eqno{(2.5)}$$
 for some $k = 1, \dots, n$ where $t_k = q_k - \Legendre{-P}{q_k}$ with $Q = q_1 q_2 \cdots q_n$ the prime factorization of $Q$, $h(-P)$ is the least $h$ such that $\mathfrak{a}^h$ is principal for each ideal $\mathfrak{a}$ in $\mathbb{Q}(\sqrt{-P})$, $u=1$ or $0$ according as $ 3 < P \equiv 3 \bmod 8$ or not, and $v = 1$ or $0$ according as $\{ A, B \}$ is or is not $\{ 3^{2N+1} \frac{3^{N-1}-1}{8}, \frac{3^{N+1}-1}{8} \}$ for odd $N>1$.  Here we set the Legendre symbol $\Legendre{-P}{q_k} = 0$ when $q_k=2$. 
\end{Theorem}

We apply this theorem with $A = 14^x$ and $B = 15^y$ for the four different
parity classes of $(x,y)$ (which yield the four pairs $(P,Q) = (1, 14 \cdot 15)$, $(15, 14)$, $(14, 15)$, or $(14 \cdot 15, 1)$).  We find that in each case the exponent $z \in \{ 1, 2, 4, 8\}$; if we suitably redefine $c$ and ignore $z=1$, we may assume $z=2$; in the next section we will deal with the case $z=2$ (for the specific case $(a,b)= (14, 15)$ we will consider quadratic residues modulo 3, 4, and 211).

\section{Case $z=2$}  

We now consider the case when $z=2$. Bennett and Billerey handled the case $z=2$ for many pairs $\{ a,b\}$ (see \cite[Sections 5.1 and 5.2]{BB}; they also handled the case $z=3$ which we will not need). More precisely, the tables accompanying \cite{BB} give all solutions to $X+Y = Z^2$ where $X$, $Y$, $Z$ are integers,  $X$ and $Y$ are $S$-units for $S = \{ 2,3,5,7\}$ or $S = \{2,3,p\}$ for primes $p$ less than 100, $\gcd(X,Y)$ is squarefree, $X \ge |Y| > 0$, and $Z>0$.  Analyzing their tables, no $X$ or $Y$ has a power of 2 exceeding 18, nor a power of 3 exceeding 15, nor a power of any prime $5 \le p <100$ exceeding 8.   We can easily check for all solutions to (1) for $ 2 \le a, b \le 20$ with $x, y \le 18$ and thus find all of the solutions in the tables accompanying \cite{BB} which are of the form (1).  

Of the 71 pairs $\{a,b\}$ (with $\gcd(a,b)=1$, $2 \le a,b \le 20$, and $a$ and $b$ are not perfect powers), Bennett and Billerey's results apply to 41 of these pairs; their tables give all possible solutions to (1) where $z=2$ with these pairs $\{a,b\}$. Indeed, 41 of the 53 solutions listed in Section 5 correspond to solutions in their tables. 

For the remaining 30 pairs $\{a,b\}$ that do not satisfy the $S$-unit conditions of \cite{BB}, we first try elementary quadratic residue congruence methods.  Assume $a<b$, fix an odd prime $p$ with $3 \le p \le 541$ (541 is the 100th prime), and consider one of the four parity classes of the exponents $(x,y)$.  We calculate if the left side $a^x + b^y$ fails to be a quadratic residue modulo $p$ for all $(x,y)$ in the given parity class modulo $p-1$. It turns out that for 18 of the remaining pairs $\{a,b\}$, each parity class has such a prime.   Similar calculations using modulus 4 eliminate three more pairs (taking care to verify that the even terms are divisible by 4).  Thus, we are left to consider the nine pairs $\{a,b\}$ that have one or more parity classes unresolved:  $(a,b)=(5,11)$ with parity classes $(x,y) = (0,1)$ and $(1,1)$; $(5,19)$ for parity class $(1,1)$; $(11,14)$ for parity classes $(0,1)$ and $(1,1)$; $(11,15)$ for parity class $(0,1)$; $(13,14)$ for parity class $(0,1)$; $(15,17)$ for parity class $(1,0)$; $(15,19)$ for parity class $(0,1)$;  $(17,19)$ for parity class $(1,1)$; and $(19,20)$ for parity class $(0,1)$.  

For the parity class $(0,1)$, we use the standard technique of analyzing a difference of squares. Let $x = 2u$.  Then $a^{2u} + b^y = c^2$ leads to $c^2 - a^{2u} = (c-a^u)(c+a^u) = b^y$.  Since $\gcd(c-a^u, c+a^u) \mid (c+a^u)-(c-a^u) = 2 a^u$ and since $\gcd(a,b)=1$, we must have $\gcd(c-a^u, c+a^u) =1$ when $c-a^u$ is odd and $\gcd(c-a^u, c+a^u) =2$ when $c-a^u$ is even.  From the possible factorizations of $b^y$ we can derive the possible $c-a^u$ and $c+a^u$; eliminating $c$ gives a simple equation in terms of $a^u$ and factors of $b^y$.    

For instance, consider $13^x + 14^y = c^2$ where $x$ is even and $y$ is odd.  Write $x=2u$; $c^2 - 13^{2u} = (c-13^u)(c+13^u) = 14^y$.  In this case, $\gcd(c-13^u, c+13^u) = 2$.  Noting that $c - 13^u < c+ 13^u$, we obtain either $c - 13^u = 2$ and $c+13^u = 7 \cdot 14^{y-1}$, or $c - 13^u = 2^{y-1} $ and $c+13^u = 2 \cdot 7^y$.  In particular, we must have $y>1$.  Eliminating $c$, we have either $7 \cdot 14^{y-1} = 2 \cdot 13^u + 2$ or $2 \cdot 7^y = 2^{y-1} + 2 \cdot 13^u$.  Viewing the first equation modulo 13, we have $7 \equiv 2 \bmod 13$ which is impossible. Viewing the second equation modulo 3, we have $2 \equiv 2^{y-1} + 2 \bmod 3$. Since $y$ is odd, $2^{y-1} \equiv 1 \bmod 3$ and we again have a contradiction.  

The pair $(11,14)$ with parity class $(0,1)$ is very similar (replace 13 by 11); viewing the two equations $7 \cdot 14^{y-1} = 2 \cdot 11^u + 2$ and $2 \cdot 7^y = 2^{y-1} + 2 \cdot 11^u$ modulo 7 yields the desired contradictions.

The difference of squares factoring method for the pair $(11, 15)$ with parity class $(0,1)$ leads to the equations $ 2 \cdot 11^u = 15^y -1$ or $ 2 \cdot 11^u = 5^y - 3^y$.  The first of these equations is impossible modulo 5.  Viewing the second modulo 11 shows that $y \equiv 0 \bmod 5$, so we set $y=5t$ and note that $5^5 - 3^5 \mid 5^{5t} - 3^{5t}$.  Since $131 \mid 5^5 - 3^5$ but $131 \nmid 2 \cdot 11^u$ we have the desired contradiction that shows the second equation is not possible.    

For the pair $(19,20)$ with parity class $(0,1)$, the difference of squares factoring method leads to the equation $2 \cdot 19^u = 10-2$ when $y=1$, which is impossible; so $y \ge 3$ and we have to consider the two equations $19^u= 2^{y-2} 5^y - 1$ or $19^u = 5^y - 2^{y-2}$.  The first equation modulo 19 implies $ y \equiv 16 \bmod 18$, but $y$ is odd so this is a contradiction.  The second equation modulo 19 is impossible.  

When $(a,b) = (15, 17)$ with parity class $(1,0)$ the same ideas hold with the parity class reversed; we set $y = 2v$.  Since $c$ is even we have $\gcd(c-17^v, c+17^v) = 1$ and the factorizations lead to two equations $2 \cdot 17^v = 15^x - 1$ or $2 \cdot 17^v = 5^x - 3^x$ where $x$ is odd.  Both equations are impossible modulo 17 for $x$ odd.     

When $(a,b)= (5, 11)$ with parity class $(0,1)$, the factoring is simpler; there is one equation $1 + 2 \cdot 5^u = 11^y$; when $y=1$, this equation has the solution $u=y=1$; this  corresponds to a solution to (1), $5^2+11^1 = 6^2$.  Assuming $ u >1$, we view $1+ 2 \cdot 5^u = 11^y$ modulo 25 to see that $y \equiv 5 \bmod 10$; when we view this equation modulo 31 we find $ y \equiv 1, 17 \bmod 30$, a contradiction.      

When $(a,b) = (15, 19)$ we also have simple factorization leading to $2 \cdot 15^u = 19^y-1$ with $y$ odd.  Viewing this modulo 5 leads to the contradiction $ 0 \equiv (-1)^y - 1 \bmod 5$.

\section{The Remaining Cases and ChatGPT}     

We are left to consider the equation $a^x + b^y = c^2$ where $x$ and $y$ are each odd, for the four pairs $(a,b) = (5,11)$, $(5,19)$, $(11,14)$, $(17,19)$.  

First we consider the pair $(11, 14)$ with parity class $(1,1)$.  If $y \ge 3$ then we view this modulo 8 to obtain $3^x \equiv c^2 \equiv 1 \bmod 8$, which is impossible since $x$ is odd.  Thus, we must have $y=1$, that is, $11^x + 14 = c^2$. If $x=1$ then we have a solution, $11+14 = 5^2$.  So we can assume $x \ge 3$.  

At this point the third student author suggested that ChatGPT might be able to solve it. The first few prompts led to invalid solutions. Fortunately, a tangential reference from the ChatGPT search located a Ph.D. thesis by Carlos Filipe Barros \cite[Prop. 3.4.2]{Ba} who proved the following:

\begin{Theorem}
The equation $X^2 - D = Y^p$, where $p \ge 7$ is prime, has no solutions for $D = 6$, 7, 11, 13, 14, 18, 19, 27, 34, 38, 40, 43, 46, 47, 54, 56, 58, 59, 79, 83, 86, 88, 91, 96. 
\end{Theorem}     

We apply this theorem with $D=14$. Of course, $11^1 + 14 = 5^2$ is a solution.  So in $11^x + 14 = c^2$ assume $x \ge 3$ and is odd.  Then by adjusting the power of 11, we may assume that $ x = p u$ for some odd prime $p$. Barros' theorem eliminates any solution with $p \ge 7$, so we only need to show that $11^{3u} + 14 = c^2$ and $11^{5u} + 14 = c^2$ have no further solutions. The software package Magma can calculate that the elliptic curve $Y^2 = X^3 + 14$ and the hyperelliptic curve $Y^2 = X^5 + 14$ have no integral solutions, hence $11^{3u} + 14 = c^2$ and $11^{5u} + 14 = c^2$ have none. We conclude that the only solution when $(a,b) = (11,14)$ has $x=y=1$.    

The case $(a,b) = (5, 11)$ is particularly interesting; a paper by Burshtein \cite{Bu} explicitly conjectures that $5^x + 11^y = c^2$ has exactly three solutions.   

We eventually realized that the methods in the Bennett and Billerey 2016 paper \cite{BB} should apply.  We used this ChatGPT prompt (along with some intermediate clarifications): \lq Use the ideas in the Bennett and Billerey paper to solve the $S$-unit equation $x+y =z^2$, where $x$ and $y$ are $S$-units with $S = \{2,5,11\}$. Explain the steps you took as well as the details for a rigorous proof. Please provide the full conductor list, the curve counts, surviving roots, database checksum and a complete verification log.'  This generated a complete list of primitive solutions to $X+Y = c^2$ where $X$ and $Y$ are $S$-units with $S = \{ 2,5,11\}$ (see Section 5), along with complete verifications of the proof.  We then used the same prompt for $S = \{2, 5, 19\}$ (see list of solutions in Section 5).  The same prompt for $S=\{2,17,19\}$ led to conductors which could not be handled by the Cremona tables or other standard methods, so we used the prompt with $S =\{17,19\}$.   

In summary, for the three remaining pairs $(a,b) = (5,11)$, $(5, 19)$, and $(17,19)$, we have 

\begin{Theorem}
Let $S = \{2, 5, 11\}$. The equation $X+Y = Z^2$, with $X$, $Y \in S$, $Z$ a positive integer and $\gcd(X, Y)$ squarefree, has exactly 42 primitive solutions with $X \ge |Y|$. The largest is $11^5 - 2 \cdot 5^3 = 401^2$. 

Let $S = \{2, 5, 19\}$. The equation $X+Y = Z^2$, with $X$, $Y \in S$, $Z$ a positive integer and $\gcd(X, Y)$ squarefree, has exactly 28 primitive solutions with $X \ge |Y|$. The largest is $2^5 \cdot 5^7 - 19 = 559^2$.

Let $S = \{17, 19\}$. The equation $X+Y = Z^2$, with $X$, $Y \in S$, $Z$ a positive integer and $\gcd(X, Y)$ squarefree, has exactly 3 primitive solutions with $X \ge |Y|$: $17 - 1 = 4^2$, $17+19 = 6^2$, $17 \cdot 19 + 1 = 18^2$. 
\end{Theorem} 

This theorem completes the proof of Theorem 1 in the remaining three cases.    
As a corollary, Theorem 5 also proves the conjecture of Burshtein \cite{Bu}, since precisely three of the 42 primitive solutions for $S = \{2,5,11\}$ are of the form $5^x + 11^y = c^2$.

\section{List of all solutions}  

We list the 53 solutions to $a^x + b^y = c^z$ with $\gcd(a,b)=1$, $a < b \le 20$, $z > 1$.      

\begin{verbatim}
a, x, b, y, c, z
2, 4, 3, 2, 5, 2
2, 1, 5, 2, 3, 3
2, 2, 5, 1, 3, 2
2, 1, 7, 1, 3, 2
2, 5, 7, 2, 3, 4
2, 2, 11, 2, 5, 3
2, 4, 11, 1, 3, 3
2, 6, 15, 2, 17, 2
2, 3, 17, 1, 5, 2
2, 5, 17, 1, 7, 2
2, 6, 17, 1, 3, 4
2, 7, 17, 3, 71, 2
2, 9, 17, 1, 23, 2
2, 3, 19, 1, 3, 3
3, 1, 5, 1, 2, 3
3, 1, 5, 3, 2, 7
3, 3, 5, 1, 2, 5
3, 2, 7, 1, 2, 4
3, 5, 10, 2, 7, 3
3, 7, 10, 1, 13, 3
3, 5, 11, 4, 122, 2
3, 1, 13, 1, 2, 4
3, 3, 13, 2, 14, 2
3, 5, 13, 1, 2, 8
3, 4, 19, 1, 10, 2
5, 4, 6, 3, 29, 2
5, 2, 7, 1, 2, 5
5, 1, 11, 1, 2, 4
5, 2, 11, 1, 6, 2
5, 5, 11, 1, 56, 2
5, 2, 12, 2, 13, 2
5, 3, 19, 1, 12,2 
6, 2, 13, 1, 7, 2
6, 1, 19, 1, 5, 2
7, 1, 11, 2, 2, 7
7, 3, 13, 2, 2, 9
7, 2, 15, 1, 2, 6
7, 4, 15, 3, 76, 2
7, 1, 18, 1, 5, 2
7, 3, 18, 1, 19, 2
7, 1, 20, 1, 3, 3
10, 1, 17, 1, 3, 3
11, 2, 12, 3, 43, 2
11, 1, 14, 1, 5, 2
12, 1, 13, 1, 5, 2
12, 1, 13, 3, 47, 2
12, 5, 13, 2, 499, 2
12, 4, 17, 2, 145, 2
13, 1, 14, 1, 3, 3
13, 1, 19, 1, 2, 5
15, 1, 17, 1, 2, 5
17, 1, 19, 1, 6, 2
18, 2, 19, 1, 7, 3
\end{verbatim}

\bigskip 

Here are the ChatGPT-verified primitive solutions to $X + Y = c^2$ where $X$ and $Y$ are $S$-units for $S=\{2,5,11\}$.

 (2, -1, 1), (2, 2, 2), (5, -4, 1), (5, -1, 2), (5, 4, 3),
    (8, 1, 3), (10, -1, 3), (11, -10, 1), (11, -2, 3), (11, 5, 4),
    (20, -11, 3), (20, 5, 5), (25, -16, 3), (25, 11, 6),
    (44, 5, 7), (50, -1, 7), (64, -55, 3), (80, -55, 5),
    (80, 1, 9), (110, -10, 10), (110, 11, 11), (121, -40, 9),
    (125, -121, 2), (125, -44, 9), (125, -4, 11), (125, 44, 13),
    (176, -55, 11), (220, 5, 15), (320, 121, 21), (440, 1, 21),
    (605, 20, 25), (704, 25, 27), (1100, -11, 33),
    (1280, -55, 35), (1331, -1250, 9), (3125, 11, 56),
    (5324, 5, 73), (14641, 2000, 129), (15125, 4, 123),
    (15625, -1936, 117), (45056, -1375, 209),
    (161051, -250, 401)

\bigskip

Here are the ChatGPT-verified primitive solutions to $X + Y = c^2$ where $X$ and $Y$ are $S$-units for $S=\{2,5,19\}$.

 (2, -1, 1), (2, 2, 2), (5, -4, 1), (5, -1, 2), (5, 4, 3),
    (8, 1, 3), (10, -1, 3), (19, -10, 3), (20, -19, 1), (20, 5, 5),
    (25, -16, 3), (38, -2, 6), (50, -1, 7), (76, 5, 9), (80, 1, 9),
    (95, 5, 10), (100, -19, 9), (125, -76, 7), (125, -4, 11),
    (125, 19, 12), (320, -95, 15), (361, 80, 21), (380, -19, 19),
    (1520, 1, 39), (3125, -1444, 41), (3610, -10, 60),
    (7220, 5, 85), (312500, -19, 559)

\section{Acknowledgements}

ChatGPT was used for many of the calculations in Section 4, in the months of September and October 2026. MathGPT was used in the months of September and October 2026 to gain a fuller understanding of the methods in Bennett and Billerey's paper.

Montana Brobston, Villanova University, Villanova, PA, USA  

Kyle Brown, Villanova University, Villanova, PA, USA 

Jake Foster, Villanova University, Villanova, PA, USA  

Yazmily Sanyet Virola, Villanova University, Villanova, PA, USA  

Robert Styer, Department of Mathematics and Statistics, Villanova University, Villanova, PA, USA {\verb| robert.styer@villanova.edu|}

\end{document}